\documentclass[11pt,letterpaper]{amsart}
\usepackage[T1]{fontenc}
\usepackage{lmodern,amsmath,amssymb,amsthm,mathtools,microtype,booktabs}
\usepackage[top=.88in,bottom=.92in,left=1.04in,right=1.04in]{geometry}
\usepackage{tikz}
\usetikzlibrary{arrows.meta,calc}
\definecolor{figInk}{HTML}{203640}
\definecolor{figTeal}{HTML}{146B6B}
\definecolor{figRust}{HTML}{A64B2B}
\definecolor{figLight}{HTML}{E3F1EF}
\definecolor{figWarm}{HTML}{FAEEE6}
\definecolor{figLine}{HTML}{A8B8BC}
\definecolor{figGray}{HTML}{52636A}
\definecolor{myorange}{RGB}{210, 118, 46}
\definecolor{mygreen}{RGB}{72, 165, 130}
\usepackage[font=small,labelfont=bf,labelsep=period]{caption}
\usepackage[hidelinks]{hyperref}
\hypersetup{pdftitle={Infinitely many nonisotopic symplectic forms on the four-torus}}
\newtheorem{mainthm}{Theorem}

\newtheorem{lemma}{Lemma}[section]
\newtheorem{cor}[lemma]{Corollary}
\theoremstyle{definition}
\newtheorem{definition}[lemma]{Definition}
\theoremstyle{remark}
\newtheorem{remark}[lemma]{Remark}
\newcommand{\T}{\mathbb T}
\newcommand{\R}{\mathbb R}
\newcommand{\Z}{\mathbb Z}
\newcommand{\C}{\mathbb C}
\newcommand{\Sa}{\mathcal S_a}
\DeclareMathOperator{\Diff}{Diff}
\DeclareMathOperator{\Symp}{Symp}
\DeclareMathOperator{\id}{id}
\DeclareMathOperator{\supp}{supp}

\newcommand{\pa}{\partial}
\title{Infinitely many nonisotopic symplectic forms
on the four-torus}
\author{Han Lou}
\address{Beijing International Center for Mathematical Research, Peking University}
\email{hlou423@gmail.com}
\author{Shuo Zhang}
\address{Schood of Mathematical Sciences, Beihang University}
\email{szhangmath@buaa.edu.cn}
\date{}

\begin{document}
\begin{abstract}
Using the exotic diffeomorphisms on $S^1\times D^3$ constructed by Budney--Gabai
and Watanabe, we prove that every square-positive cohomology class on the
four-torus contains infinitely many pairwise nonisotopic K\"ahler-type
symplectic forms, all diffeomorphic to its translation-invariant representative.
We also prove that the orbit maps from both $\Diff_\pa(S^1\times D^3)$ and
$\Diff_\pa(D^4)$ inject on path components and on all higher homotopy groups of
the space of symplectic forms, yielding in particular a nontrivial class from
the exotic diffeomorphism of $D^4$ constructed by Kang--Park--Taniguchi. In
addition, we determine precisely when two forms related by a diffeomorphism
supported in a disk become isotopic on a finite cover, and we deduce the
existence of nonisotopic K\"ahler-type forms on a bielliptic surface.
\end{abstract}

\maketitle

\tableofcontents

\section{Introduction}
A fundamental question in symplectic topology is the \emph{uniqueness problem}:
given a closed smooth manifold $M$ and a cohomology class $a\in H^2(M;\R)$
represented by a symplectic form, is the space $\Sa$ of symplectic forms in the
class $a$ (equipped with the $C^\infty$ topology) connected \cite{Salamon,MS17}?
Two forms in $\Sa$ are called \emph{isotopic} if they lie in the same path
component of $\Sa$; by Moser's stability theorem, this holds if and only if they
are pulled back to one another by a diffeomorphism smoothly isotopic to the
identity. In dimensions $2n\ge 6$, nonisotopic cohomologous symplectic forms
have long been known, beginning with McDuff's and Salamon's examples in dimension $8$
and $6$ \cite{MS17,McDuff87}. In
dimension~$4$, the picture is far more rigid: Seiberg--Witten theory forces any
two cohomologous symplectic forms to share the same canonical class (and hence
to be formally homotopic whenever $M$ is simply connected)
\cite{Taubes94,Salamon}, and uniqueness holds up to diffeomorphism on $\C P^2$
\cite{Gromov,Taubes94} and up to diffeomorphism on all rational and ruled
surfaces \cite{LM96,LL01}. Although Seiberg--Witten invariants and surgery
constructions produce closed $4$-manifolds admitting non-deformation-equivalent
symplectic forms \cite{MT99}, distinguishing \emph{diffeomorphic} cohomologous
symplectic forms up to isotopy requires obstructing smooth mapping classes from
being represented by symplectomorphisms---a phenomenon intimately tied to the
topology of $4$-dimensional diffeomorphism groups.

Recent progress on $4$-dimensional diffeomorphism groups has transformed this
question. On open $4$-manifolds, Wang gave the first examples of infinitely many
pairwise nonisotopic symplectic forms standard at infinity on $S^1\times D^3$
\cite{Wang}, combining the exotic diffeomorphisms of Budney--Gabai \cite{BG} and
Watanabe \cite{Wtube} with Evans's weak contractibility of
$\Symp_c(\C^*\times\C,\omega_{\mathrm{std}})$ \cite{Evans}. On closed
$4$-manifolds, Lin, Wu, Xie, and Zhang constructed infinitely many pairwise
nonisotopic, diffeomorphic, cohomologous symplectic forms on irrational ruled
surfaces using a closed-surface Dax invariant and barbell diffeomorphisms
\cite{LWXZ}, answering the closed $4$-manifold uniqueness question in the
negative. Meanwhile, the higher homotopy groups of $\Sa$ reflect the topology of
$\Diff_\pa(D^4)$ and $\Diff^+(S^4)$, where Watanabe detected nontrivial rational
homotopy classes \cite{Wdisk} and Kang, Park, and Taniguchi constructed an
exotic diffeomorphism of $S^4$ \cite{KPT}. For the four-torus $\T^4=\R^4/\Z^4$
with its standard orientation, Salamon conjectured that $\Sa$ is connected for
every class $a\in H^2(\T^4;\R)$ of positive square, $\langle a^2,[\T^4]\rangle>0$
\cite[Conjecture~4.2]{Salamon}. Every such class admits a unique
translation-invariant representative $\omega_a$, which is symplectic because its
square is constant and has positive integral. Recall that a symplectic form is
\emph{of K\"ahler type} if it admits a compatible integrable complex structure; in particular, $\omega_a$ is of K\"ahler type, since any
constant complex structure on $\R^4$ compatible with the lift of $\omega_a$
descends to $\T^4$.

In this paper we disprove Salamon's conjecture by pulling back
$\omega_a$ along exotic diffeomorphisms supported in embedded regions of $\T^4$. Write
$D^r$ for the closed unit ball in $\R^r$, and consider two embeddings into
$\T^4$: embed $D^4$ into $(0,1)^4$, and
embed $S^1\times D^3$ by taking the product of the identity on $S^1=\R/\Z$ with
such an embedding of $D^3$ into $(0,1)^3$. Denote either embedding by $e$. Let
$\Diff_\pa(D^4)$ and $\Diff_\pa(S^1\times D^3)$ be the groups of diffeomorphisms
equal to the identity near the boundary. For $h$ in $\Diff_\pa(D^4)$ or $\Diff_\pa(S^1\times D^3)$, define $e_*h\in \Diff(\mathbb{T}^4)$ as $e\circ h\circ e^{-1}$ on the image of $e$ and identity elsewhere.  The forms $\omega_a$ and $(e_*h)^*\omega_a$ are
cohomologous because their difference is supported in the interior of the
embedded region and, by Poincar\'e duality,
$H_c^2(\operatorname{int}D^4;\R)\cong H_2(D^4;\R)=0$ and
$H_c^2(S^1\times\operatorname{int}D^3;\R)\cong H_2(S^1\times D^3;\R)=0$.
Moreover, pulling back a compatible constant complex structure by $e_*h$ shows
that $(e_*h)^*\omega_a$ is of K\"ahler type. We therefore obtain the orbit maps
\[
  \mathcal{O}_{\omega_a}\colon\Diff_\pa(S^1\times D^3)\longrightarrow\Sa
  \qquad\text{and}\qquad
  \mathcal{O}_{\omega_a}\colon\Diff_\pa(D^4)\longrightarrow\Sa,
\]
each given by $h\longmapsto (e_*h)^*\omega_a$.

\begin{mainthm}\label{thm:components}
The orbit map $\mathcal{O}_{\omega_a}\colon\Diff_\pa(S^1\times D^3)\to\Sa$ is injective
on path components, and for every $k\geq 1$ it induces an injection
\[
  \pi_k(\Diff_\pa(S^1\times D^3),\id)\longrightarrow\pi_k(\Sa,\omega_a).
\]
In particular, every class of positive square on $\T^4$ contains infinitely many
pairwise nonisotopic K\"ahler-type symplectic forms. Moreover, the set
$\pi_0\Sa$ is countably infinite.
\end{mainthm}

\begin{mainthm}\label{thm:families}
The orbit map $\mathcal{O}_{\omega_a}\colon\Diff_\pa(D^4)\to\Sa$ is injective on path
components and induces an injection
\[
  \pi_k(\Diff_\pa(D^4),\id)\longrightarrow\pi_k(\Sa,\omega_a),
  \qquad k\geq1 .
\]
In particular, $\pi_1(\Sa,\omega_a)$ contains an element of infinite order
represented by a loop of K\"ahler-type forms equal to $\omega_a$ outside
$e(D^4)$.
\end{mainthm}

\begin{mainthm}\label{thm:covers}
Let $p\colon\widetilde{\T}^4\to\T^4$ be a connected finite cover of degree $d$,
and let $h\in\Diff_\pa(D^4)$. The forms $p^*\omega_a$ and $p^*(e_*h)^*\omega_a$
are isotopic in the class $p^*a$ if and only if $[h]^d=1$ in
$\pi_0\Diff_\pa(D^4)$. For the class constructed by Kang, Park and Taniguchi,
the two forms are isotopic precisely when $d$ is even.
\end{mainthm}

For example, let $\bar h\colon S^4\to S^4$ be the extension of
$h\in\Diff_\pa(D^4)$ by the identity, where $S^4=\R^4\cup\{\infty\}$. Whenever
$\bar h$ is not smoothly isotopic to the identity, Theorem~\ref{thm:families}
places $\omega_a$ and $(e_*h)^*\omega_a$ in distinct path components of $\Sa$;
Kang, Park and Taniguchi construct such a diffeomorphism $h$
\cite[proof of Theorem~1.1, p.~35]{KPT}. Since $\Sa$ is open in the affine space
of closed representatives of $a$, it is locally path connected, so its connected
components coincide with its path components. These forms therefore provide a
counterexample to the four-torus case of the uniqueness conjecture
\cite[Conjecture~4.2]{Salamon}.

Our construction also settles a question of Entov and Verbitsky \cite{EV19}, who
explicitly left open whether cohomologous K\"ahler-type symplectic forms on a
torus must be isotopic. Theorem~\ref{thm:components} answers this question in
the negative in real dimension four, even when isotopies are allowed to pass
through arbitrary symplectic forms in the fixed cohomology class. Notice that
any two cohomologous K\"ahler forms compatible with the \emph{same} complex
structure are joined by their straight-line segment in $\Sa$, so the compatible
integrable complex structure must vary across our examples. In the quotient
setting of Corollary~\ref{cor:quot}, this relates with Li and Ning's
uniqueness of symplectic forms up to homologically trivial diffeomorphism on
bielliptic surfaces \cite{LiNing}: although our forms on the bielliptic surface are related by
a diffeomorphism supported in a $4$-ball (and hence acting trivially on
homology), they nevertheless lie in distinct isotopy classes.

On the closed torus $\T^4$, unlike on the open manifold $S^1\times D^3$
\cite[Theorem~1]{Wang}, an isotopy may move points throughout the complement of
$e(S^1\times D^3)$. Our cylinder lemma (Lemma~\ref{lem:cut}) overcomes this
obstacle by recovering the smooth mapping class rel boundary from an isotopy on
$\T^4$.

\textbf{Acknowledgement} HL is partially supported by NSFC (No. 12631007). Recently, Zhang \cite{Zhang} wrote a note that generalizes our results to $\Sigma\times \T^2$, where $\Sigma$ is a closed surface with positive genus, and discusses the relationship with Donaldson's genmetric flow. We appreciate his perspective and generalization.

\textbf{AI Disclosure} 
The authors came up with the idea of constructing two nonisotopic cohomologous symplectic forms by extending exotic diffeomorphisms of the disc constructed by \cite{KPT} to torus, utilizing the periodic structure of the torus. Then the authors used ChatGPT 6.2 Astra to formulate the key lemma and find potential generalizations. ChatGPT 6.2 Astra then suggested using the same lemma on exotic diffeomorphisms of the tube $S^1\times D^3$ from \cite{BG,Wtube} to produce infinitely many nonisotopic cohomologous symplectic forms and generalizing the results from $\pi_0$ to general $\pi_k$ using a parametrized version of the key lemma. Theorem \ref{thm:covers} was also found by ChatGPT 6.2 Astra. Finally, Gemini 4 Neon was used to improve the writing. We take full responsibility for the mathematical content.

\section{Cutting a circle factor}
For the arguments involving homotopy groups, we need the following parametrized version of Moser's theorem, whose proof is almost exactly the same as the standard version. Let $P$ be a compact metrizable space. We use the elements in $P$ as extra parameters for diffeomorphisms, differential forms, etc. 
\begin{lemma}[Moser's theorem with parameters]\label{lem:moser}
Let $\phi_b\in\Diff(\T^4)$, $b\in P$, be a
continuous family of diffeomorphisms, and let $\omega_{b,t}$ be a homotopy in
$\Sa$ from $\omega_a$ to $\phi_b^*\omega_a$, i.e. $\omega_{b, t}$ is continuous in $b$ and smooth in $t$. Then there is a continuous family $\phi_{b,t}$ of
smooth isotopies such that $\phi_{b, 0}=\phi_b$ and $\phi_{b, 1}\in\Symp(\T^4,\omega_a)$. Furthermore, if $\phi_b(x)=x$ and $(\omega_{b, t})_x=(\omega_a)_x$ for some $x$ in $\T^4$, then $\phi_{b, t}(x)=x$.
\end{lemma}

Let $M$ be a compact manifold, possibly with corners, and let $S^1=\R/\Z$. Now we will construct a compactly supported iotopy on $M\times \mathbb{R}$ from an isotopy on $M\times S^1$.
The covering projection and the translations of the cover are
\[
\begin{aligned}
\pi &\colon M\times\R\longrightarrow M\times S^1, & (x,s)&\longmapsto(x,[s]),\\
T_c &\colon M\times\R\longrightarrow M\times\R, & (x,s)&\longmapsto(x,s+c)
\qquad(c\in\R).
\end{aligned}
\]
An isotopy \emph{rel boundary} fixes a common neighborhood of the indicated
boundary pointwise.

\begin{definition}\label{def:lift}
Let $\omega$ be a symplectic form on $M\times S^1$ whose lift $\Omega=\pi^*\omega$
to $M\times\R$ is invariant under every translation $T_c$. Choose a compact set
$B\subset\operatorname{int}(M)\times(0,1)$.
Suppose $\phi_b\colon M\times S^1\to M\times S^1$, $b\in P$, is a family of
diffeomorphisms supported in $\pi(\operatorname{int}(B))$. Denote by
$\widetilde{\phi}_b\colon M\times(0,1)\to M\times(0,1)$ the lift of $\phi_b$
satisfying $\pi\circ\widetilde{\phi}_b(\widetilde{x})=\phi_b\circ\pi(\widetilde{x})$.
By translation, define
$\widetilde{\phi}_{b,N}\colon M\times(N,N+1)\to M\times(N,N+1)$ as
$\widetilde{\phi}_{b,N}=T_N\circ\widetilde{\phi}_b\circ T_N^{-1}$. Finally,
define $\widetilde{\psi}_{b,N}\colon M\times[0,N+1]\to M\times[0,N+1]$ as the
extension of $\widetilde{\phi}_{b,N}$ by the identity. See Figure 1.
\end{definition}

\begin{lemma}[Cylinder lemma]\label{lem:cut}
Suppose $\phi_{b,t}\colon M\times S^1\to M\times S^1$, $b\in P$, is a family of
smooth isotopies from $\phi_b$ to symplectomorphisms of $(M\times S^1,\omega)$,
rel $\pa M\times S^1$, i.e.\ $\phi_{b,0}=\phi_b$, $\phi_{b,1}$ is a
symplectomorphism of $(M\times S^1,\omega)$, and $\phi_{b,t}(x)=x$ for $x$ in a neighborhood of $\pa M\times S^1$. Assume that $\phi_{b,t}$ and all its derivatives depend
continuously on $b$. Then for every
sufficiently large integer $N$, there is a family of smooth isotopies $\widetilde{\psi}_{b, N, t}$ from
$\widetilde{\psi}_{b,N}$ to symplectomorphisms $\widetilde{\Psi}_b$ of
$\bigl(M\times[0,N+1],\Omega|_{M\times[0,N+1]}\bigr)$ through maps fixed on neighborhoods of both end faces $M\times\{0,N+1\}$ and the sides
$\pa M\times[0,N+1]$. Moreover, $\widetilde{\psi}_{b, N, t}$ and all its derivatives depend continuously on $b$ and $\widetilde{\psi}_{b, N, t}(x)=x$ if $\phi_{b, t}(x)=x$.
\end{lemma}

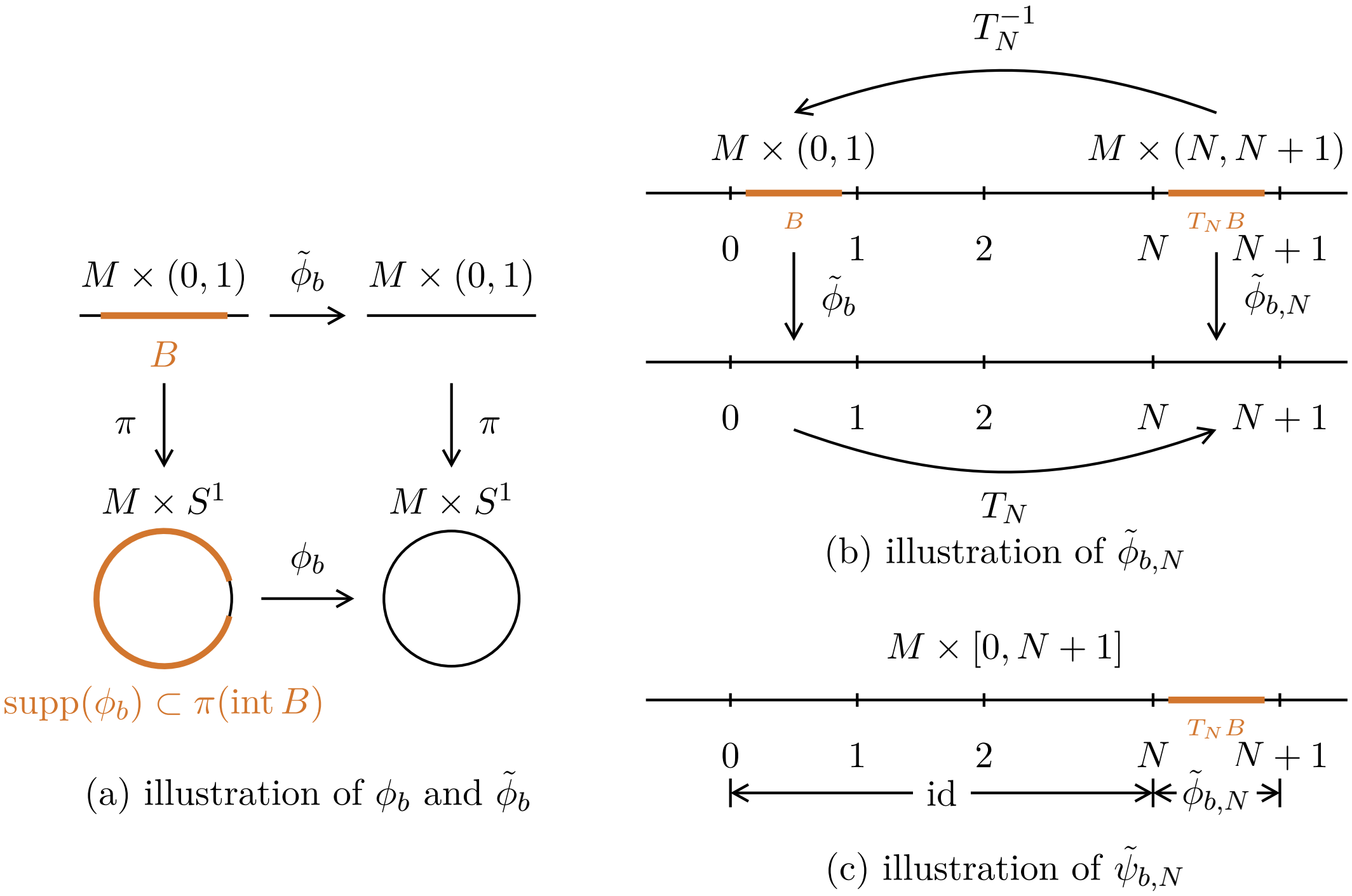
\begin{figure}[htbp]
  \centering
  \begin{tikzpicture}[>= {Straight Barb[length=4.5pt, width=5pt]}, scale=0.88]

    \draw[thick] (0.1, 2.30) -- (2.1, 2.30);
    \draw[myorange, line width=2pt] (0.35, 2.30) -- (1.85, 2.30)
      node[midway, below=3pt] {$B$};
    \node at (1.1, 2.75) {$M \times (0,1)$};

    \draw[thick, ->] (2.35, 2.30) -- (3.25, 2.30)
      node[midway, above=3pt] {$\tilde{\phi}_b$};

    \draw[thick] (3.5, 2.30) -- (5.5, 2.30);
    \node at (4.5, 2.75) {$M \times (0,1)$};

    \draw[thick, ->] (1.1, 1.50) -- (1.1, 0.50)
      node[midway, left=4pt] {$\pi$};
    \draw[thick, ->] (4.5, 1.50) -- (4.5, 0.50)
      node[midway, right=4pt] {$\pi$};

    \node at (1.1, 0.12) {$M \times S^1$};
    \draw[thick] (1.1, -1.05) circle (0.80);
    \draw[myorange, line width=1.8pt] (1.1, -1.05) ++(15:0.80)
      arc[start angle=15, end angle=345, radius=0.80];
    \node[myorange] at (1.1, -2.30) {$\supp(\phi_b) \subset \pi(\operatorname{int} B)$};

    \draw[thick, ->] (2.25, -1.05) -- (3.35, -1.05)
      node[midway, above=3pt] {$\phi_b$};

    \node at (4.5, 0.12) {$M \times S^1$};
    \draw[thick] (4.5, -1.05) circle (0.80);

    \node at (2.8, -3.35) {(a) illustration of $\phi_b$ and $\tilde{\phi}_b$};

    \draw[thick, ->] (13.55, 4.70) to[bend right=20]
      node[midway, above=2pt] {$T_N^{-1}$} (8.55, 4.70);

    \node at (8.55, 4.25) {$M \times (0,1)$};
    \node at (13.55, 4.25) {$M \times (N, N+1)$};

    \draw[thick] (6.8, 3.75) -- (15.1, 3.75);
    \foreach \x/\lbl in {7.8/0, 9.3/1, 10.8/2, 12.8/N, 14.3/N+1} {
      \draw[thick] (\x, 3.67) -- (\x, 3.83);
      \node[below=7pt, text height=1.5ex, text depth=0.25ex] at (\x, 3.67) {$\lbl$};
    }

    \draw[myorange, line width=2pt] (7.98, 3.75) -- (9.12, 3.75)
      node[midway, below=1pt] {\tiny $B$};
    \draw[myorange, line width=2pt] (12.98, 3.75) -- (14.12, 3.75)
      node[midway, below=1pt] {\tiny $T_N B$};

    \draw[thick, ->] (8.55, 3.05) -- (8.55, 2.00)
      node[midway, right=4pt] {$\tilde{\phi}_b$};
    \draw[thick, ->] (13.55, 3.05) -- (13.55, 2.00)
      node[midway, right=4pt] {$\tilde{\phi}_{b,N}$};

    \draw[thick] (6.8, 1.75) -- (15.1, 1.75);
    \foreach \x/\lbl in {7.8/0, 9.3/1, 10.8/2, 12.8/N, 14.3/N+1} {
      \draw[thick] (\x, 1.67) -- (\x, 1.83);
      \node[below=7pt, text height=1.5ex, text depth=0.25ex] at (\x, 1.67) {$\lbl$};
    }

    \draw[thick, ->] (8.55, 0.95) to[bend right=20]
      node[midway, below=2pt] {$T_N$} (13.55, 0.95);

    \node at (11.05, -0.50) {(b) illustration of $\tilde{\phi}_{b,N}$};

    \node at (11.05, -1.65) {$M \times [0, N+1]$};

    \draw[thick] (6.8, -2.25) -- (15.1, -2.25);
    \foreach \x/\lbl in {7.8/0, 9.3/1, 10.8/2, 12.8/N, 14.3/N+1} {
      \draw[thick] (\x, -2.33) -- (\x, -2.17);
      \node[below=7pt, text height=1.5ex, text depth=0.25ex] at (\x, -2.33) {$\lbl$};
    }

    \draw[myorange, line width=2pt] (12.98, -2.25) -- (14.12, -2.25)
      node[midway, below=1pt] {\tiny $T_N B$};

    \draw[thick] (7.8, -3.52) -- (7.8, -3.18);
    \draw[thick] (12.8, -3.52) -- (12.8, -3.18);
    \draw[thick] (14.3, -3.52) -- (14.3, -3.18);

    \draw[thick, <->] (7.8, -3.35) -- (12.8, -3.35)
      node[midway, fill=white, inner sep=4pt] {$\id$};
    \draw[thick, <->] (12.8, -3.35) -- (14.3, -3.35)
      node[midway, fill=white, inner sep=1.5pt] {$\tilde{\phi}_{b,N}$};

    \node at (11.05, -4.25) {(c) illustration of $\tilde{\psi}_{b,N}$};

  \end{tikzpicture}
  \caption{The lifts $\widetilde{\phi}_b$, $\widetilde{\phi}_{b,N}$, and the
  extended map $\widetilde{\psi}_{b,N}$ on $M\times[0,N+1]$.}
  \label{fig:lifts}
\end{figure}

\begin{proof}
\begin{figure}[htbp]
\centering
\begin{tikzpicture}[
  x=1cm,y=-.85cm,
  every node/.style={font=\small,text=figInk,inner sep=0pt},
  cmpheading/.style={anchor=west,font=\small\bfseries},
  cmplabel/.style={anchor=east},
  cmpframe/.style={draw=figLine,line width=.5pt},
  pics/cmpdisk/.style={code={
    \draw[draw=figRust,fill=figWarm,line width=.65pt] (0,0) ellipse (.53 and .23);
    \node at (0,0) {$#1$};
  }},
  cmptick/.style={draw=figGray,line width=.5pt}
]
\node[cmpheading] at (0,0) {Translate the right-hand correction on $M\times[0,N+1]$};
\foreach \x/\sval in {2.7/0,12.23/N,14.58/{N+1}} {
  \node at (\x,.46) {$\sval$};
  \draw[cmptick] (\x,.64)--(\x,.83);
}
\node[anchor=east,text=figGray] at (2.36,.46) {$s$};
\foreach \y/\rightstart/\rightend/\rightcenter/\form/\rightlabel in {
  1.08/9.16/11.92/10.54/{\Omega(0)=\widehat\Omega_N}/{T_{-N}^*\xi_-},
  2.24/11.51/14.27/12.89/{\Omega(1)=\Omega_{N+1}}/{T_{-N-1}^*\xi_-}} {
  \node[cmplabel] at (2.38,\y) {$\form$};
  \draw[cmpframe] (2.7,\y-.32) rectangle (14.58,\y+.32);
  \draw[figLine,densely dashed] (12.23,\y-.32)--(12.23,\y+.32);
  \draw[fill=figLight,draw=figTeal,rounded corners=4pt]
    (3.12,\y-.23) rectangle (5.38,\y+.23);
  \node at (4.25,\y) {$\xi_+$};
  \draw[fill=figWarm,draw=figRust,rounded corners=4pt]
    (\rightstart,\y-.23) rectangle (\rightend,\y+.23);
  \node at (\rightcenter,\y) {$\rightlabel$};
}
\draw[figRust,line width=.8pt,-{Stealth[length=2mm]}]
  (10.54,1.44)--(12.89,1.89);
\node[anchor=west,text=figRust] at (12.98,1.67) {$T_1$};

\node[cmpheading] at (0,3.14) {Cancel the common copies on $M\times[0,N+1]$};
\node at (4.32,3.66) {First strip};
\node at (10.80,3.66) {$N$th strip};
\node at (13.40,3.66) {Last strip};
\fill[figWarm!55!white] (12.23,3.96) rectangle (14.58,6.14);
\draw[cmpframe] (2.7,3.96) rectangle (14.58,6.14);
\foreach \x in {5.94,9.36,12.23} {
  \draw[cmpframe] (\x,3.96)--(\x,6.14);
}
\draw[cmpframe] (2.7,4.68)--(14.58,4.68);
\draw[figGray,line width=.75pt] (2.7,5.40)--(14.58,5.40);
\foreach \y/\row in {4.32/{\widehat\chi_{N,0}},5.04/{\chi_{N+1,0}^{-1}},5.77/{\widetilde\psi_N^{-1}}} {
  \node[cmplabel] at (2.38,\y) {$\row$};
  \node[text=figGray] at (7.65,\y) {$\cdots$};
}
\foreach \x in {4.32,10.80} {
  \pic at (\x,4.32) {cmpdisk={\widetilde\phi}};
  \pic at (\x,5.04) {cmpdisk={\widetilde\phi^{-1}}};
  \node at (\x,5.77) {$\id$};
}
\node at (13.40,4.32) {$\id$};
\pic at (13.40,5.04) {cmpdisk={\widetilde\phi^{-1}}};
\pic at (13.40,5.77) {cmpdisk={\widetilde\phi^{-1}}};
\end{tikzpicture}

\caption{Comparison of consecutive cylinders. Translating the right-hand
correction by one unit joins $\widehat\Omega_N$ to $\Omega_{N+1}$. In strip
coordinates, $\chi_{N+1,0}^{-1}\circ\widehat\chi_{N,0}$ is the identity on the
first $N$ strips and $\widetilde\phi^{-1}$ on the last.}
\label{fig:compare}
\end{figure}
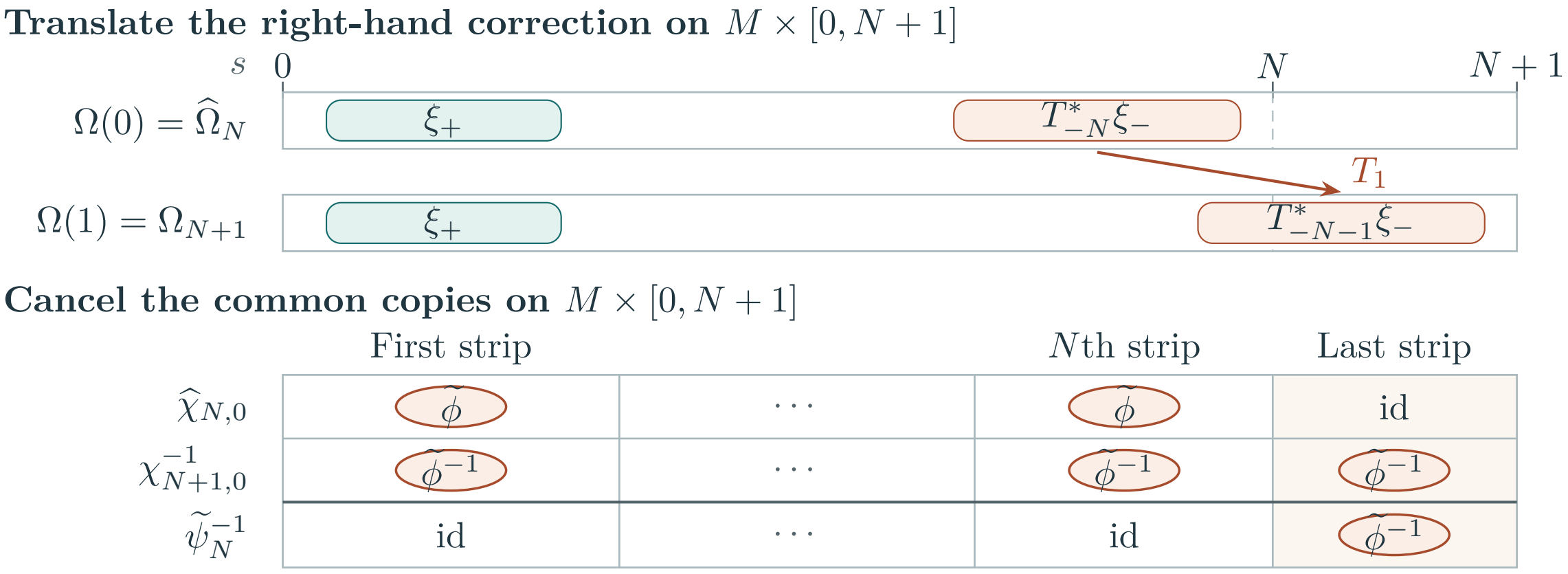

Lift $\phi_{b,t}$ to $\widehat{\phi}_{b,t}\colon M\times\R\to M\times\R$ with
$\pi\circ\widehat{\phi}_{b,t}=\phi_{b,t}\circ\pi$, where
$\widehat{\phi}_{b,0}(\widetilde{x})=\widetilde{\phi}_{b,k}(\widetilde{x})$ for
$\widetilde{x}\in M\times(k,k+1)$ ($k\in\Z$) and extends to $M\times\R$ by the
identity. By the covering homotopy property, $\widehat{\phi}_{b,t}$ depends
continuously on $b$, and uniqueness of lifts gives
$\widehat{\phi}_{b,t}\circ T_1=T_1\circ\widehat{\phi}_{b,t}$. Since
$\phi_{b,t}(x)=x$ for $x$ in a common neighborhood of $\pa M\times S^1$, we have
$\widehat{\phi}_{b,t}(\widetilde{x})=\widetilde{x}$ for $\widetilde{x}$ in a
common neighborhood of $\pa M\times\R$. Since $\phi_{b,1}$ is a
symplectomorphism, we have $\widehat{\phi}_{b,1}^*\Omega=\Omega$.

Choose $\varepsilon>0$ so that every $\widehat{\phi}_{b,0}$ is the identity on
$M\times[-\varepsilon,\varepsilon]$. Let $U$ and $V$ be open neighborhoods of
the compact set
$\bigcup_{b\in P,\,t\in[0,1]}\widehat{\phi}_{b,t}(M\times[-\varepsilon,\varepsilon])$
such that
$\bigcup_{b\in P,\,t\in[0,1]}\widehat{\phi}_{b,t}(M\times[-\varepsilon,\varepsilon])
\subset\overline{V}\subset U$.
Let $f$ be a compactly supported smooth function on $M\times\R$ such that $f=1$
on $V$ and $\supp(f)\subset U$. Let $\rho_{b,t}$ be the flow of the vector field
$f\,\frac{d\widehat{\phi}_{b,t}}{dt}\circ\widehat{\phi}_{b,t}^{-1}$ with
$\rho_{b,0}=\id$. Then $\rho_{b,t}=\widehat{\phi}_{b,t}$ on
$M\times[-\varepsilon,\varepsilon]$ and $\rho_{b,t}(\widetilde{x})=\widetilde{x}$
on a common neighborhood of $\pa M\times\R$, and there is $r>\varepsilon$
independent of $b$ and $t$ such that $\supp(\rho_{b,t})\subset M\times[-r,r]$.

\begin{figure}[htbp]
  \centering
  \begin{tikzpicture}[scale=1.0]

    \fill[myorange!50!white] (-0.42, -0.9) rectangle (0.42, 0.9);

    \fill[mygreen!50!white]
      (-5.0, -0.9) -- (-1.40, -0.9)
       arc[start angle=-90, end angle=0, radius=0.25]
       -- (-1.15, 0.65)
       arc[start angle=0, end angle=90, radius=0.25]
       -- (-5.0, 0.9) -- cycle;

    \fill[mygreen!50!white]
      (5.0, -0.9) -- (1.40, -0.9)
      arc[start angle=-90, end angle=-180, radius=0.25]
      -- (1.15, 0.65)
      arc[start angle=180, end angle=90, radius=0.25]
      -- (5.0, 0.9) -- cycle;

    \fill[mygreen!50!white] (-5.0, 0.72) rectangle (5.0, 0.9);
    \fill[mygreen!50!white] (-5.0, -0.9) rectangle (5.0, -0.72);

    \draw[line width=1.4pt] (-5.0, 0.9) -- (5.0, 0.9);
    \draw[line width=1.4pt] (-5.0, -0.9) -- (5.0, -0.9);
    \draw[line width=1.4pt] (0, -0.9) -- (0, 0.9);

    \node[myorange] at (0, 2.00) {$\rho_{b,t} = \hat{\phi}_{b,t}$};
    \node[myorange] at (0, 1.38) {$M \times [-\varepsilon, \varepsilon]$};
    \node at (0, -1.38) {$M \times \{0\}$};
    \node[mygreen!65!black] at (-3.1, 0) {$\rho_{b,t} = \id$};
    \node[right=8pt] at (5.0, 0) {$M \times \R$};

  \end{tikzpicture}
  \caption{Illustration of the localized flow $\rho_{b,t}$ on $M\times\R$.}
  \label{fig:rho}
\end{figure}
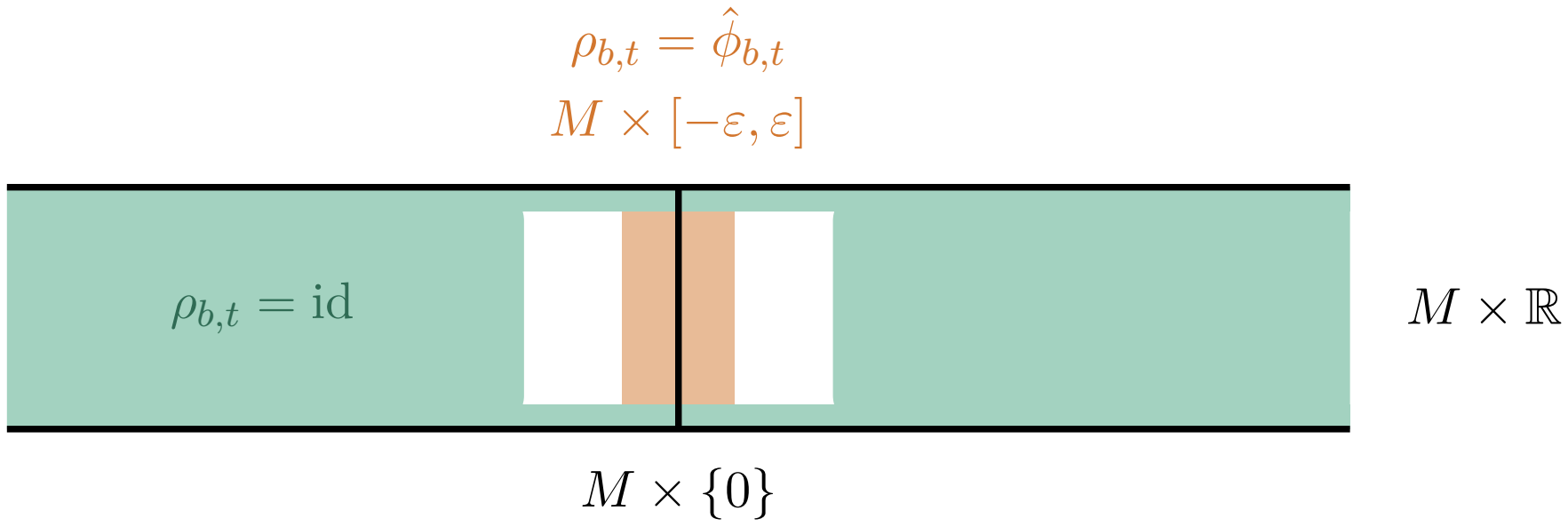

Suppress $b$ from the notation for the remainder of the proof. For every integer
$L>2r$, the maps $\rho_t$ and $T_L\circ\rho_t\circ T_{-L}$ have disjoint
supports for all $t$. Their composition
$\kappa_{L,t}=\rho_t\circ(T_L\circ\rho_t\circ T_{-L})\colon M\times\R\to M\times\R$
agrees with $\widehat{\phi}_t$ on $M\times[-\varepsilon,\varepsilon]$ and, by
periodicity, on $M\times[L-\varepsilon,L+\varepsilon]$. Hence
$\kappa_{L,t}^{-1}\circ\widehat{\phi}_t$ is the identity on
$M\times[-\varepsilon,\varepsilon]$ and $M\times[L-\varepsilon,L+\varepsilon]$,
and takes $M\times[0,L]$ to itself. Furthermore,
\[
  \chi_{L,t}:=(\kappa_{L,t}^{-1}\circ\widehat{\phi}_t)|_{M\times[0,L]}\colon
  M\times[0,L]\longrightarrow M\times[0,L]
\]
is a smooth isotopy rel $\pa(M\times[0,L])$ with
$\chi_{L,0}=\widehat{\phi}_0|_{M\times[0,L]}$.

Since $\rho_1=\widehat{\phi}_1$ near $s=0$, the compactly supported closed form
$\rho_1^*\Omega-\Omega$ vanishes there. Let $\xi_+$ (resp.\ $\xi_-$) be the
restriction of $\rho_1^*\Omega-\Omega$ to $M\times\{s>0\}$ (resp.\
$M\times\{s<0\}$) extended to $M\times\R$ by zero. Then
$\rho_1^*\Omega-\Omega=\xi_++\xi_-$.

Since $\rho_1^*\Omega=\Omega+\xi_++\xi_-$, we have
\[
  \kappa_{L,1}^*\Omega=T_{-L}^*\rho_1^*T_L^*(\Omega+\xi_++\xi_-).
\]
Since $T_L^*\Omega=\Omega$ and $\xi_+|_{M\times\{s\le 0\}}=0$, we have
\[
  T_{-L}^*\rho_1^*T_L^*\Omega=\Omega+T_{-L}^*\xi_-
\]
on $M\times[0,L]$. Because $\supp(\rho_1)\subset M\times[-r,r]$ and $2r<L$, on
$M\times[0,L-r]$ we have
$T_L\circ\rho_1\circ T_{-L}(x,s)=T_L\circ\rho_1(x,s-L)=T_L(x,s-L)=(x,s)$,
i.e.\ $T_L\circ\rho_1\circ T_{-L}=\id$; thus
$T_{-L}^*\rho_1^*T_L^*\xi_+=\xi_+$ and $T_{-L}^*\rho_1^*T_L^*\xi_-=\xi_-=0$.
On $M\times[L-r,L]$, the map $T_L\circ\rho_1\circ T_{-L}$ takes
$M\times[L-r,L]$ to $M\times[L-r,L+r]$; since $\rho_1=\id$ on
$M\times[L-r,L+r]$, we have $\rho_1^*\Omega-\Omega=0$, i.e.\ $\xi_+=\xi_-=0$
there. Thus
\[
  \Omega_L:=\kappa_{L,1}^*\Omega=\Omega+\xi_++T_{-L}^*\xi_-
\]
on $M\times[0,L]$, and $\chi_{L,1}^*\Omega_L=\Omega|_{M\times[0,L]}$.

For $N>2r$, extend $\chi_{N,t}$ from $M\times[0,N]$ to $M\times[0,N+1]$ by the
identity, and denote the extended map by $\widehat{\chi}_{N,t}$. Extend
$\Omega_N$ to $\widehat{\Omega}_N$ on $M\times[0,N+1]$ by $\Omega$. Then the
family of forms
\[
  \Omega(u)=(\Omega+\xi_++T_{-N-u}^*\xi_-)|_{M\times[0,N+1]}
  \qquad\text{for }0\le u\le 1
\]
connects $\widehat{\Omega}_N$ to $\Omega_{N+1}$. Since $N>2r$, the two
corrections $\xi_+$ and $T_{-N-u}^*\xi_-$ have disjoint supports, and each form
$\Omega+\xi_\pm$ is symplectic, so $\Omega(u)$ is symplectic for all
$u\in[0,1]$. Since $T_{-N-u}$ is the flow of $-\partial_s$ shifted by $-N$,
Cartan's formula gives
\[
  \partial_u\Omega(u)
  =-T_{-N-u}^*(\mathcal{L}_{\partial_s}\xi_-)|_{M\times[0,N+1]}
  =-d\bigl(T_{-N-u}^*(\iota_{\partial_s}\xi_-)\bigr)|_{M\times[0,N+1]}.
\]
Note that $T_{-N-u}^*(\iota_{\partial_s}\xi_-)=0$ on a common neighborhood of
$\pa(M\times[0,N+1])$. By Moser's trick, there is an isotopy
$\eta_u\colon M\times[0,N+1]\to M\times[0,N+1]$ such that $\eta_u=\id$ on a
common neighborhood of $\pa(M\times[0,N+1])$, $\eta_0=\id$, and
$\eta_u^*\Omega(u)=\widehat{\Omega}_N$.

Then $\widetilde{\Psi}^{-1}:=\chi_{N+1,1}^{-1}\circ\eta_1\circ\widehat{\chi}_{N,1}$
is a symplectomorphism of $\bigl(M\times[0,N+1],\Omega|_{M\times[0,N+1]}\bigr)$.
On $M\times(N,N+1)$, we have
$\chi_{N+1,0}^{-1}\circ\eta_0\circ\widehat{\chi}_{N,0}=\widetilde{\phi}_N^{-1}$,
while on $M\times[0,N]$, we have
$\chi_{N+1,0}^{-1}\circ\eta_0\circ\widehat{\chi}_{N,0}=\id$
(Figure~\ref{fig:compare}). Thus
$\chi_{N+1,0}^{-1}\circ\eta_0\circ\widehat{\chi}_{N,0}=\widetilde{\psi}_N^{-1}$,
and $(\chi_{N+1,t}^{-1}\circ\eta_t\circ\widehat{\chi}_{N,t})^{-1}$ is a smooth
isotopy rel boundary between $\widetilde{\psi}_N$ and the symplectomorphism
$\widetilde{\Psi}$. Since all choices are uniform in $b$, both flows depend
continuously on $b$ with the stated derivatives, and both vector fields vanish
wherever $\phi_{b,t}$ is constantly $\id$.
\end{proof}

\begin{remark}[Fixed-collar model]\label{rem:collar}
Throughout, all families are continuous in the $C^\infty$ topology, and an
isotopy \emph{rel boundary} fixes a common neighborhood of the indicated
boundary pointwise. In the $C^\infty$ topology, a continuous family in
$\Diff_\pa(D^4)$ or $\Diff_\pa(S^1\times D^3)$ does not automatically fix a
uniform neighborhood of the boundary, since the collar on which each map equals
the identity may shrink arbitrarily close to the boundary as the parameter
varies. However, conjugating by radial shrinking in the ball coordinates shows
that the subgroup fixing a prescribed boundary collar is homotopy equivalent to
the full group. We use this fixed-collar model throughout so that all families
are supported uniformly away from the boundary.
\end{remark}

\section{Cutting the three or four circle factors}
Suppose that a family $e_*h_b$, where $h_b\in\Diff_\pa(S^1\times D^3)$
(resp.\ $h_b\in\Diff_\pa(D^4)$), is smoothly isotopic to a family of
symplectomorphisms $S_{0,b}\in\Symp(\T^4,\omega_a)$. We apply the cylinder
lemma inductively three (resp.\ four) times. Set $\phi^{(0)}_b=e_*h_b$. 

First, consider $\T^4$ as $S^1\times \T^2\times S^1$ (resp. $\T^3\times S^1$). Denote by $M_1:=S^1\times \T^2$ (resp. $\T^3$). For an integer $N_1$, construct $\widetilde{\psi}_{b, N_1}$ from $\phi^{(0)}_b$ as in Definition 2.2, i.e. $\widetilde{\phi}^{(0)}_b$ is the lift of $\phi^{(0)}_b$ to $M_1\times (0, 1)$ and then $\widetilde{\psi}_{b, N_1}$ is the extension of $T_{N_1}\circ \widetilde{\phi}^{(0)}_b\circ T_{-N_1}$ by identity to $M_1\times [0, N_1+1]$. Applying Cylinder Lemma to the isotopy from $\left(\phi^{(0)}_b\right)^{-1}$ to $S_{0, b}^{-1}$ on $M_1\times S^1$, for sufficiently large $N_1$, there is a family of smooth isotopies $\widetilde{\psi}_{b, N_1, t}$ from  $\widetilde{\psi}_{b, N_1}^{-1}$ to a symplectomorphism $S_{1, b}$ of $M_1\times [0, N_1+1]$.

Second, consider $M_1\times [0, N_1+1]$ as $S^1\times \T^2\times [0, N_1+1]=S^1\times S^1\times [0, N_1+1]\times S^1$ (resp. $\T^3\times[0, N_1+1]=\T^2\times [0, N_1+1]\times S^1$). Denote by $M_2:=S^1\times S^1\times [0, N_1+1]$ (resp. $\T^2\times [0, N_1+1]$). Let $\phi^{(1)}_b:=\widetilde{\psi}_{b, N_1}^{-1}$. Then $\widetilde{\psi}_{b, N_1, t}$ is a smooth isotopy on $M_2\times S^1$ taking $\left(\phi^{(1)}_b\right)^{-1}$ to symplectomorphism $S_{1, b}^{-1}$. As in the first step we can apply Cylinder Lemma to $\widetilde{\psi}_{b, N_1, t}$ to get a family of smooth isotopies $\widetilde{\psi}_{b, N_2, t}$ on $M_2\times [0, N_2+1]$ with $\widetilde{\psi}_{b, N_2, 1}$ symplectomorphisms denoted by $S_{2, b}$.

We can repeat the above steps. At step $j$, write the current domain as $M_j\times S^1$
with $x_j$ as the last factor, where
\[
  M_j=S^1\times I_1\times\cdots\times I_{j-1}\times\T^{3-j}
  \quad\bigl(\text{resp.\ } I_1\times\cdots\times I_{j-1}\times\T^{4-j}\bigr),
  \qquad I_i=[0,N_i+1].
\]
Taking as input the isotopy from $\phi^{(j-1)}_b$ to $S_{j-1, b}$ obtained at
the previous step, choose $N_j$ as in Lemma~\ref{lem:cut} and consider the
resulting isotopy from $\widetilde{\psi}_{b, N_j}^{-1}$ to $\widetilde{\Psi}^{-1}_b$
on $M_j\times I_j$. Its initial map $f^{(j)}=\widetilde{\psi}_{N_j}^{-1}$ is the
translated copy of $(f^{(j-1)})^{-1}$ in the last strip, extended by the
identity, while its endpoint $S_{j, b}=\widetilde{\Psi}^{-1}_b$ is a symplectomorphism
that may move points throughout the product. The table below lists the domains
in the original coordinate order.

\begin{center}
\small
\begin{tabular}{@{}llll@{}}
\toprule
Map & Domain for the tube & Domain for the disk \\
\midrule
$\phi_b^{(0)}$ & $S^1\times\T^3$ & $\T^4$ \\
$\phi_b^{(1)}$ & $S^1\times I_1\times\T^2$ & $I_1\times\T^3$ \\
$\phi_b^{(2)}$ & $S^1\times I_1\times I_2\times S^1$ & $I_1\times I_2\times\T^2$\\
$\phi_b^{(3)}$ & $S^1\times I_1\times I_2\times I_3$ & $I_1\times I_2\times I_3\times S^1$\\
$\phi_b^{(4)}$ & & $I_1\times I_2\times I_3\times I_4$\\
\bottomrule
\end{tabular}
\end{center}

Each cut translates the support of $\phi_b^{(j-1)}$ by $N_j$ in the $x_j$ direction
while leaving its remaining uncut ball coordinates in $(0,1)$, so $\phi_b^{(j)}$
fixes a neighborhood of the next cutting slice. Furthermore, the isotopy fixes a
common collar of every face already introduced, and each lift of $\omega_a$
retains the original constant coefficients. The hypotheses of Lemma~\ref{lem:cut}
are therefore verified at every stage for the entire family. After three
(resp.\ four) cuts, extending by the identity yields a compactly supported
symplectomorphism $S_3\in\Symp_c(S^1\times\R^3,\Omega)$
(resp.\ $S_4\in\Symp_c(\R^4,\Omega)$) together with a smooth isotopy in
$\Diff_c(S^1\times\R^3)$ (resp.\ $\Diff_c(\R^4)$) to the translated copy of
$h^{-1}$ (resp.\ $h$), with the supports of all maps in the family contained in
a single compact set. Here $\Diff_c$ and $\Symp_c$ denote the groups of
compactly supported diffeomorphisms and symplectomorphisms, respectively,
equipped with the direct-limit topology over compact supports.

By the results in \cite{Evans} \cite{Gromov} \cite{MS17}, the spaces $\Symp_c(\R^4, \Omega)$ and $\Symp_c(S^1\times\R^3, \Omega)$ are contractible. Then we have the following lemma.
\begin{lemma}\label{lem:models}
Let $\Omega$ be the lift of $\omega_a$ to $\R^4$ (resp.\ $S^1\times\R^3$). Every
element of $\Symp_c(\R^4,\Omega)$ (resp.\ $\Symp_c(S^1\times\R^3,\Omega)$) is
smoothly isotopic to $\id$ in $\Diff_c(\R^4)$ (resp.\ $\Diff_c(S^1\times\R^3)$)
through maps supported in a common compact set. Likewise, a based sphere in
$\Symp_c(\R^4,\Omega)$ (resp.\ $\Symp_c(S^1\times\R^3,\Omega)$) with common
compact support admits a based nullhomotopy in $\Diff_c(\R^4)$
(resp.\ $\Diff_c(S^1\times\R^3)$) with common compact support.
\end{lemma}

\begin{proof}[Proof of Theorems~\ref{thm:components} and \ref{thm:families}]
Let $h,g\in\Diff_\pa(S^1\times D^3)$ (resp.\ $\Diff_\pa(D^4)$), and suppose that
a path in $\Sa$ joins $(e_*g)^*\omega_a$ to $(e_*h)^*\omega_a$. Setting
$u=h\circ g^{-1}$ and pulling back by $(e_*g)^{-1}$ gives a path in $\Sa$ from
$\omega_a$ to $(e_*u)^*\omega_a$. By Lemma~\ref{lem:moser}, $e_*u$ is smoothly
isotopic to a symplectomorphism in $\Symp(\T^4,\omega_a)$. So we can apply Lemma \ref{lem:cut} three (resp.\
four) times to get a diffeomorphism in $S^1\times \mathbb{R}^3$ (resp. $\mathbb{R}^4$) that is $u^{-1}$ (resp. $u$) or in a ball and identity elsewhere. In addition we get smooth isotopies (through compactly supported maps) of the above diffeomorphism to compactly supported symplectomorphisms. But Lemma~\ref{lem:models} produces a smooth isotopy in
$\Diff_c(S^1\times\R^3)$ (resp.\ $\Diff_c(\R^4)$), with common compact support,
from the copy of $u^{-1}$ (resp.\ $u$) to $\id$. Hence $[u]=1$ and $[h]=[g]$


Budney and Gabai \cite[Theorem~3.15]{BG} and Watanabe
\cite[Corollary~1.5]{Wtube} proved that $\pi_0\Diff_\pa(S^1\times D^3)$ is
infinite; its image under $\mathcal{O}_{\omega_a}$ yields the infinitely many pairwise
nonisotopic forms in Theorem~\ref{thm:components}. Because $\Sa$ is locally path
connected and second countable in the $C^\infty$ topology, it has at most
countably many path components, so $\pi_0\Sa$ is countably infinite.

Now let $h_b$, $b\in S^k$, be a based family in $\Diff_\pa(S^1\times D^3)$
(resp.\ $\Diff_\pa(D^4)$), using the fixed-collar model of
Remark~\ref{rem:collar}, whose image under $\mathcal{O}_{\omega_a}$ is nullhomotopic. A
based nullhomotopy provides a homotopy in $\Sa$ from $\omega_a$ to
$(e_*h_b)^*\omega_a$, constant at the basepoint. Applying Lemma~\ref{lem:moser}
followed by three (resp.\ four) applications of the cylinder lemma gives a based
family in $\Symp_c(S^1\times\R^3,\Omega)$ (resp.\ $\Symp_c(\R^4,\Omega)$),
joined to the translated copies of $h_b^{-1}$ (resp.\ $h_b$) by a smooth isotopy
in $\Diff_c(S^1\times\R^3)$ (resp.\ $\Diff_c(\R^4)$) with common compact
support, stationary at the basepoint. Applying Lemma~\ref{lem:models} and
concatenating the two homotopies yields a based nullhomotopy of the translated
copies of $h_b^{-1}$ (resp.\ $h_b$) in $\Diff_c(S^1\times\R^3)$ (resp.\
$\Diff_c(\R^4)$) whose supports all lie in a single compact set. Undoing the
translations and the affine placement defining $e$ turns the initial sphere into
the extension by the identity of $h_b^{-1}$ (resp.\ $h_b$), still with all
supports in one compact set $K$. Because of this common support bound, a single
sufficiently small radial dilation $D_\delta(q,z)=(q,\delta z)$ (resp.\
$D_\delta(z)=\delta z$) satisfies
$D_\delta(K)\subset S^1\times\operatorname{int}D^3$ (resp.\
$D_\delta(K)\subset\operatorname{int}D^4$) away from the fixed boundary collar,
so conjugating the entire nullhomotopy by $D_\delta$ places it inside
$\Diff_\pa(S^1\times D^3)$ (resp.\ $\Diff_\pa(D^4)$). Varying the dilation
factor from $1$ to $\delta$ joins $h_b^{-1}$ (resp.\ $h_b$) to its conjugate rel
boundary while fixing the basepoint, and taking pointwise inverses in the tube
case produces a based nullhomotopy of $h_b$ in $\Diff_\pa(S^1\times D^3)$
(resp.\ $\Diff_\pa(D^4)$). Finally, since
$\pi_1\Diff_\pa(D^4)\otimes\mathbb Q\ne0$ by Watanabe \cite[\S1]{Wdisk}, an
element of infinite order in $\pi_1(\Diff_\pa(D^4),\id)$ maps to an element of
infinite order in $\pi_1(\Sa,\omega_a)$, represented by a loop of K\"ahler-type
forms agreeing with $\omega_a$ outside $e(D^4)$.
\end{proof}

\section{Finite covers and a bielliptic surface}
\begin{proof}[Proof of Theorem~\ref{thm:covers}]
In its pulled-back affine coordinates, the covering torus is $\R^4/\Lambda$ for
an index-$d$ sublattice $\Lambda\subset\Z^4$, and $p^*\omega_a$ is the
translation-invariant representative of $p^*a$. The embedding $e$ lifts to $d$
embeddings $e_i\colon D^4\hookrightarrow\widetilde{\T}^4$ with pairwise disjoint
images. Define $\widetilde F\in\Diff(\widetilde{\T}^4)$ to equal
$e_i h e_i^{-1}$ on each $e_i(D^4)$ and $\id$ elsewhere; then
$p\circ\widetilde F=(e_*h)\circ p$, and consequently
$p^*(e_*h)^*\omega_a=\widetilde F^*p^*\omega_a$.

Any two orientation-preserving embeddings of a closed $4$-ball into the interior
of a connected oriented $4$-manifold are isotopic as parametrized embeddings
\cite[Ch.~8, \S3]{Hirsch}. By isotopy extension, extending $h$ by the identity
from any two such disks yields diffeomorphisms in the same ambient smooth
mapping class. The product $\widetilde F=\prod_{i=1}^d (e_i)_*h$ over the $d$
lifted disks therefore lies in the same smooth mapping class as $(e_1)_*(h^d)$.
Since smoothly isotopic diffeomorphisms pull back $p^*\omega_a$ to forms joined
by a path of cohomologous symplectic forms, identifying $\R^4/\Lambda$ with
$\T^4$ via an oriented basis of $\Lambda$ and placing $e_1(D^4)$ in these
coordinates allows us to apply Theorem~\ref{thm:families}: the two lifted forms
are isotopic if and only if $[h]^d=1$ in $\pi_0\Diff_\pa(D^4)$.

Extension by the identity, $h\mapsto\bar h$, identifies $\pi_0\Diff_\pa(D^4)$
with $\pi_0\Diff^+(S^4)$ \cite[\S1]{Wdisk}. Indeed, restricting diffeomorphisms
of $S^4$ to the complementary closed disk defines a fibration with fiber
$\Diff_\pa(D^4)$ whose base, the space of oriented parametrized disks in $S^4$,
is homotopy equivalent to the oriented orthonormal frame bundle of $S^4$.
Rotations identify $SO(5)$ with this frame bundle, so the base is connected and
restriction is surjective on $\pi_1$, giving the claimed isomorphism on $\pi_0$.
For the example of Kang, Park and Taniguchi, $\bar h$ is smoothly isotopic to a
deck involution representing a nontrivial mapping class
\cite[proof of Theorem~1.1, p.~35]{KPT}, so $[h]$ has order two.
\end{proof}

\begin{cor}\label{cor:quot}
Let $G$ be a finite group of odd order acting freely on $\T^4$ by
orientation-preserving affine transformations, and let $X=\T^4/G$. Then every
class of positive square on $X$ contains two nonisotopic K\"ahler-type
symplectic forms.
\end{cor}
\begin{proof}
Write $q\colon\T^4\to X$ for the quotient map. If $b\in H^2(X;\R)$ satisfies
$\langle b^2,[X]\rangle>0$, then $q^*b$ has positive square. By uniqueness,
the translation-invariant representative $\omega_{q^*b}$ of $q^*b$ is
$G$-invariant because $G$ acts by affine transformations, and hence
$\omega_{q^*b}$ descends to a symplectic form $\omega_b$ on $X$; by injectivity
of $q^*$ over $\R$, the form $\omega_b$ represents $b$. Averaging a constant
metric $g$ on $\T^4$ over the linear holonomy of $G$ and defining $A$ by
$g(Av,w)=\omega_{q^*b}(v,w)$ yields a compatible constant complex structure
$J=A(-A^2)^{-1/2}$ invariant under the linear holonomy, which descends to an
integrable complex structure on $X$.

Choose $h\in\Diff_\pa(D^4)$ representing the order-two class of
Theorem~\ref{thm:covers}, and let $e_X\colon D^4\hookrightarrow X$ be an
orientation-preserving embedding. The forms $\omega_b$ and
$((e_X)_*h)^*\omega_b$ are of K\"ahler type and cohomologous since
$H_c^2(\R^4;\R)=0$. An isotopy between them would lift to $\T^4$, where the
$|G|$ lifted copies of $h$ represent the same smooth mapping class as $h^{|G|}$
extended from a single disk. Theorem~\ref{thm:families} would then force
$[h]^{|G|}=1$, contradicting $[h]^{|G|}=[h]\ne 1$ since $|G|$ is odd.
\end{proof}

For example, let $E$ be an elliptic curve, let $t\in E$ be a point of exact
order three, and set $\zeta=e^{2\pi i/3}$ and $E_\zeta=\C/(\Z+\zeta\Z)$. The
transformation $(z,w)\mapsto(z+t,\zeta w)$ generates a free holomorphic affine
action of order three on $E\times E_\zeta$. Its quotient is a bielliptic surface
\cite[Table~1]{BDN}, so Corollary~\ref{cor:quot} applies to every class of
positive square on this surface.

\bibliographystyle{amsalpha}
\bibliography{references}

@article{BDN,
  author  = {Belmans, P. and Demleitner, A. and N{\'u}{\~n}ez, P.},
  title   = {The {Albanese} morphism for hyperelliptic varieties},
  journal = {Indag. Math.},
  year    = {2026},
  volume  = {37},
  pages   = {1450--1475},
  doi     = {10.1016/j.indag.2025.10.004}
}

@article{BG,
  author  = {Budney, R. and Gabai, D.},
  title   = {Knotted {$3$}-balls in {$S^4$}},
  journal = {arXiv: 1912.09029},
  year    = {2019},
  volume  = {},
  pages   = {},  
}

@article{EV19,
  author  = {Entov, M. and Verbitsky, M.},
  title   = {Erratum: {Unobstructed} symplectic packing for tori and hyper-{K}{\"a}hler manifolds},
  journal = {J. Topol. Anal.},
  year    = {2019},
  volume  = {11},
  pages   = {249--250},
  doi     = {10.1142/S1793525318920012}
}

@article{Evans,
  author  = {Evans, J. D.},
  title   = {Symplectic mapping class groups of some {Stein} and rational surfaces},
  journal = {J. Symplectic Geom.},
  year    = {2011},
  volume  = {9},
  pages   = {45--82},
  doi     = {10.4310/JSG.2011.v9.n1.a4}
}

@article{Gromov,
  author  = {Gromov, M.},
  title   = {Pseudo holomorphic curves in symplectic manifolds},
  journal = {Invent. Math.},
  year    = {1985},
  volume  = {82},
  pages   = {307--347},
  doi     = {10.1007/BF01388806}
}

@book{Hirsch,
  author    = {Hirsch, M. W.},
  title     = {Differential Topology},
  series    = {Graduate Texts in Mathematics},
  volume    = {33},
  publisher = {Springer},
  year      = {1976}
}

@article{KPT,
  author  = {Kang, S. and Park, J. and Taniguchi, M.},
  title   = {Exotic diffeomorphisms and psc metrics on the {$4$}-sphere},
  journal = {arXiv: 2611.37808v1},
  year    = {2026},
  volume  = {},
  pages   = {}, 
}

@incollection{LM96,
  author    = {Lalonde, F. and McDuff, D.},
  title     = {{$J$}-curves and the classification of rational and ruled symplectic {$4$}-manifolds},
  booktitle = {Contact and Symplectic Geometry ({Cambridge}, 1994)},
  series    = {Publ. Newton Inst.},
  volume    = {8},
  publisher = {Cambridge Univ. Press},
  year      = {1996},
  pages     = {3--42}
}

@article{LL01,
  author  = {Li, T.-J. and Liu, A.-K.},
  title   = {Uniqueness of symplectic canonical class, surface cone and symplectic cone of {$4$}-manifolds with {$b^+=1$}},
  journal = {J. Differential Geom.},
  year    = {2001},
  volume  = {58},
  pages   = {331--370},
  doi     = {10.4310/jdg/1090348329}
}

@article{LWXZ,
  author  = {Lin, J. and Wu, W. and Xie, Y. and Zhang, B.},
  title   = {{Dax} invariants, light bulbs, and isotopies of symplectic structures},
  journal = {arXiv: 2501.16083},
  year    = {2025},
  volume  = {},
  pages   = {},
}

@article{McDuff87,
  author  = {McDuff, D.},
  title   = {Examples of symplectic structures},
  journal = {Invent. Math.},
  year    = {1987},
  volume  = {89},
  pages   = {13--36},
  doi     = {10.1007/BF01404672}
}

@book{MS17,
  author    = {McDuff, D. and Salamon, D.},
  title     = {Introduction to Symplectic Topology},
  edition   = {3rd},
  series    = {Oxford Graduate Texts in Mathematics},
  publisher = {Oxford University Press},
  year      = {2017}
}

@article{MT99,
  author  = {McMullen, C. T. and Taubes, C. H.},
  title   = {{$4$}-manifolds with inequivalent symplectic forms and {$3$}-manifolds with inequivalent fibrations},
  journal = {Math. Res. Lett.},
  year    = {1999},
  volume  = {6},
  pages   = {681--696},
  doi     = {10.4310/MRL.1999.v6.n6.a8}
}

@article{Salamon,
  author  = {Salamon, D.},
  title   = {Uniqueness of symplectic structures},
  journal = {Acta Math. Vietnam.},
  year    = {2013},
  volume  = {38},
  pages   = {123--144},
  doi     = {10.1007/s40306-012-0004-x}
}

@article{Taubes94,
  author  = {Taubes, C. H.},
  title   = {The {Seiberg}--{Witten} invariants and symplectic forms},
  journal = {Math. Res. Lett.},
  year    = {1994},
  volume  = {1},
  pages   = {809--822},
  doi     = {10.4310/MRL.1994.v1.n6.a15}
}

@article{Wang,
  author  = {Wang, L.},
  title   = {A note on a nontrivial connected component of the space of symplectic structures},
  journal = {Algebr. Geom. Topol.},
  year    = {2026},
  volume  = {26},
  pages   = {2705--2708},
  doi     = {10.2140/agt.2026.26.2705}
}

@article{Wdisk,
  author        = {Watanabe, T.},
  title         = {Some exotic nontrivial elements of the rational homotopy groups of {$\mathrm{Diff}(S^4)$}},
  journal = {arXiv: 1812.02448},
  year          = {2018},
  volume = {},
  pages = {},
}

@article{Wtube,
  author        = {Watanabe, T.},
  title         = {Theta-graph and diffeomorphisms of some {$4$}-manifolds},
  journal = {arXiv: 2005.09545},
  year          = {2020},
  volume = {},
  pages = {},
}

@article{Zhang,
  author        = {Zhang, B.},
  title         = {The symplectic {I}gusa lemma and isotopies of symplectic structures},
  journal = {https://www.math.umd.edu/~bzh/},
  year          = {2026},
  volume = {},
  pages = {},
}

@article{LiNing,
  author        = {Li, T.-J. and Ning, S.},
  title         = {The spaces of Kähler and holomorphically tamed symplectic forms on closed 4-manifolds},
  journal = {arXiv: 2607.18778},
  year          = {2026},
  volume = {},
  pages = {},
}
\end{document}